\documentclass[a4paper]{amsart}

\usepackage{amssymb}
\usepackage{mathtools}
\usepackage{microtype}
\usepackage{cite}
\usepackage{xcolor}
\definecolor{figblue}{HTML}{1F5591}
\definecolor{figteal}{HTML}{1F8A70}
\definecolor{figamber}{HTML}{B8860B}
\usepackage{hyperref}
\hypersetup{
    colorlinks=true,
    linkcolor=figblue,
    urlcolor=figamber!70!black,
    citecolor=figteal!80!black,
    pdfauthor={Ryuma Orita},
    pdftitle={Symplectic quasi-states and quantum localization in Berezin--Toeplitz quantization},
    pdflang={en},
    pdfdisplaydoctitle=true,
    bookmarksnumbered=true,
}
\usepackage{bookmark}

\allowdisplaybreaks
\theoremstyle{plain}
\newtheorem{theorem}{Theorem}[section]
\newtheorem{lemma}[theorem]{Lemma}
\newtheorem{proposition}[theorem]{Proposition}
\newtheorem{corollary}[theorem]{Corollary}

\theoremstyle{definition}
\newtheorem{definition}[theorem]{Definition}
\newtheorem{example}[theorem]{Example}

\theoremstyle{remark}
\newtheorem{remark}[theorem]{Remark}

\numberwithin{equation}{section}

\theoremstyle{plain}
\newtheorem{maintheorem}{Theorem}

\DeclareMathOperator{\Prob}{Prob}
\DeclareMathOperator{\supp}{supp}
\DeclareMathOperator{\tr}{tr}
\DeclareMathOperator{\dist}{dist}
\newcommand{\R}{\mathbb R}
\newcommand{\Pcal}{\mathcal P}
\newcommand{\Ical}{\mathcal I}
\newcommand{\norm}[1]{\lVert#1\rVert}
\newcommand{\defterm}[1]{\textup{\textbf{#1}}}

\title[Symplectic quasi-states and quantum localization]{Symplectic quasi-states and quantum localization in Berezin--Toeplitz quantization}
\author{Ryuma Orita}
\address[Ryuma Orita]{Department of Mathematics, Faculty of Science, Niigata University, Niigata 950-2181, Japan}
\email{\href{mailto:orita.math.sc@niigata-u.ac.jp}{orita.math.sc@niigata-u.ac.jp}}
\urladdr{\url{https://ryuma-orita.netlify.app/}}
\subjclass[2020]{Primary 81S10; Secondary 53D20, 81P15, 81P18}
\keywords{Partial symplectic quasi-state, pseudoheavy fiber, Berezin--Toeplitz quantization, spectral projection, postselection}
\begin{document}
{\tiny\selectfont}
\begin{abstract}
We relate the symplectic rigidity of a fiber to the probability of
localizing a quantum state on it. For a Poisson-commuting family on
a closed symplectic manifold, a partial symplectic quasi-state
constrains the distribution of observable values at the centers of
coherent mixtures. In Berezin--Toeplitz quantization we measure the
sum of squared deviations from a prescribed value. Its fiber is
pseudoheavy exactly when the maximal detection probability has
a positive lower limit in every fixed spectral window about zero.
For windows $[0,r_\hbar]$ shrinking with $\hbar=o(r_\hbar)$, the
maximum converges to the capacity of the fiber. The maximum tends
to one exactly for heavy fibers, and the minimum does so exactly for
superheavy fibers. The capacity is also the largest limiting
success probability of an admissible Toeplitz filtering protocol
whose posterior concentrates at the prescribed value.
For any fixed input sequence we characterize attainable posterior
limits at exact success probabilities $q_\hbar$ with
$\hbar=o(q_\hbar)$. For two spins we construct one input sequence
whose attainable point masses at $q_\hbar=\sqrt\hbar$ correspond
exactly to a continuum of pseudoheavy fibers of zero capacity.
\end{abstract}
\maketitle

\section{Introduction}

Can the maximal probability of detecting a fiber stay bounded away
from zero in each fixed spectral window yet tend to zero in shrinking
windows? This happens for a continuum of fibers on $S^2\times S^2$
(Example~\ref{ex:countable}). Under the preparation constraints below,
the capacity of a fiber gives the limiting maximal detection
probability for windows shrinking more slowly than $\hbar$. It also
gives the largest limiting success probability of a filter that
concentrates the outcomes at the corresponding value.

Entov and Polterovich introduced partial symplectic quasi-states
\cite{EP} and the notions of heaviness and superheaviness
\cite[Definition~1.3]{EP09}. Every superheavy set meets every heavy
set, and heavy sets cannot be displaced from
themselves by Hamiltonian diffeomorphisms
\cite[Theorem~1.3]{KO}. Kawasaki and the author proved that an
involutive map on a closed symplectic manifold always has a
pseudoheavy fiber, even when no fiber is heavy \cite[Theorem~1.7, Proposition~3.1]{KO}.

\subsection{Fibers and preparations}\label{subsec:main}
Let $\zeta$ be a partial symplectic quasi-state on a closed symplectic
manifold $M$, as defined in Section~\ref{sec:probability}. A nonempty
closed subset $K\subset M$ is \defterm{heavy} if $\zeta(F)\geq\min_KF$
for every $F\in C(M,\R)$, and \defterm{superheavy} if
$\zeta(F)\leq\max_KF$ for every such $F$. It is \defterm{pseudoheavy} if
for every open neighborhood $U$ of $K$ there is $F\in C(M,\R)$ with
$\supp F\subset U$ and $\zeta(F)>0$. All three notions depend on $\zeta$.

Let $\Phi\colon M\to\R^d$ be smooth and involutive, so its components
Poisson-commute. We impose no rank condition. Write $Y=\Phi(M)$,
$K_y=\Phi^{-1}(y)$ and $\Prob(Y)$ for the Borel probability measures
on $Y$. We use $\mu(a)=\int_Y a\,d\mu$ and denote weak convergence
by $\rightharpoonup$. The family
\[
 \Pcal=\left\{\,\mu\in\Prob(Y)\;\middle|\;
 \mu(a)\leq\zeta(a\circ\Phi)\text{ for all }a\in C(Y,\R)
 \,\right\}
\]
is nonempty, compact and convex by Proposition~\ref{prop:representation}.
The capacity of a closed set $K\subset M$ is
\[
 \tau_\zeta(K)=\inf\{\,\zeta(f)\mid f\in C(M,[0,1]),\ f|_K=1\,\}.
\]

Let $\hbar$ run through a fixed positive sequence tending to zero.
We assume (\ref{ax:povm})--(\ref{ax:product}) of
Section~\ref{subsec:assumptions}. In particular, we have a normalized
positive operator-valued measure (POVM) $G_\hbar$ on $M$, coherent
projectors $\Pi_{\hbar,x}$ and operators $T_\hbar(F)=\int F\,dG_\hbar$.
In our first experiment we draw a center $x$ with law $\lambda$
and prepare $\Pi_{\hbar,x}$. We allow the mixtures
\begin{equation}\label{eq:allowed-mixtures}
 \mathcal A_\hbar=
 \left\{\int_M\Pi_{\hbar,x}\,d\lambda(x)
 \;\middle|\; \lambda\in\Prob(M),\ \Phi_*\lambda\in\Pcal\right\}.
\end{equation}
Only the distribution of $\Phi(x)$ is constrained. Maximizing the
expectation of $T_\hbar(a\circ\Phi)$ over these mixtures recovers
$\zeta(a\circ\Phi)$ in the limit by \eqref{eq:recover-zeta}.

\subsection{Spectral localization}
For $y\in Y$ consider the positive operator and its spectral projection
\begin{equation}\label{eq:spectral-window}
 D_{\hbar,y}=\sum_{j=1}^d(T_\hbar(\Phi_j)-y_j I)^2,\qquad
 P_{\hbar,y}(r)=\mathbf1_{[0,r]}(D_{\hbar,y}).
\end{equation}
The parameter $r$ measures a \emph{squared} deviation. This experiment
uses one self-adjoint operator and makes sense even if the quantized
components fail to commute. For a density operator $\rho$, we call
$\tr(\rho P_{\hbar,y}(r))$ the \defterm{detection probability} in the
window $[0,r]$. Let $M_\hbar(y,r)$ and $m_\hbar(y,r)$ be its maximum and
minimum over $\rho\in\mathcal A_\hbar$. Both extrema exist by compactness.

\begin{maintheorem}[Spectral localization]\label{main:spectral}
Assume \textup{(\ref{ax:povm})}--\textup{(\ref{ax:product})}.
For $y\in Y$ and $r_\hbar>0$ with $r_\hbar\to0$ and
$\hbar=o(r_\hbar)$, one has
\begin{align}
 \lim_{\hbar\to0}M_\hbar(y,r_\hbar)
   &=\max_{\mu\in\Pcal}\mu(\{y\})=\tau_\zeta(K_y),\label{eq:max-window}\\
 \lim_{\hbar\to0}m_\hbar(y,r_\hbar)
   &=\inf_{\mu\in\Pcal}\mu(\{y\}).\label{eq:min-window}
\end{align}
Moreover,
\begin{align*}
 K_y\text{ is pseudoheavy}
  &\quad\Longleftrightarrow\quad
    \liminf_{\hbar\to0}M_\hbar(y,r)>0\text{ for all }r>0,\\
 K_y\text{ is heavy}
  &\quad\Longleftrightarrow\quad M_\hbar(y,r_\hbar)\to1,\\
 K_y\text{ is superheavy}
  &\quad\Longleftrightarrow\quad m_\hbar(y,r_\hbar)\to1.
\end{align*}
\end{maintheorem}

In Example~\ref{ex:countable} both limits vanish on a continuum of
pseudoheavy fibers. If $\Pcal$ consists of all probability
measures on a two-point set, the maximum tends to one and the minimum
to zero at either point. Section~\ref{sec:examples}
constructs both types of examples on $S^2\times S^2$.

\subsection{Postselection}
For a family of density operators $(\rho_\hbar)$ let $\nu_\hbar$ be
the law of $E_\hbar=\Phi_*G_\hbar$ in $\rho_\hbar$. The input family
is \defterm{admissible} if every weak cluster point of $\nu_\hbar$
belongs to $\Pcal$. This holds whenever $\rho_\hbar\in\mathcal A_\hbar$.

A Toeplitz filter $F_\hbar\in C(M,[0,1])$ has success operator
$\mathcal K_\hbar=T_\hbar(F_\hbar)$. Measuring $E_\hbar$ on the
successful branch gives the unnormalized law
\[
 \sigma_\hbar(B)=
 \tr(\mathcal K_\hbar\rho_\hbar\mathcal K_\hbar E_\hbar(B)).
\]
The success probability is $q_\hbar=\sigma_\hbar(Y)$. When $q_\hbar>0$,
the posterior law is $\eta_\hbar=\sigma_\hbar/q_\hbar$.
A protocol $(\rho_\hbar,F_\hbar)$ is admissible if its input family
is admissible. Eventually positive success means $q_\hbar>0$ for
all sufficiently small $\hbar$. We write $q\eta\leq\mu$ if $q\eta(B)\leq\mu(B)$
for every Borel set $B\subset Y$.

\begin{maintheorem}[Postselection]\label{main:classification}
Assume \textup{(\ref{ax:povm})}--\textup{(\ref{ax:product})} and let
$\eta\in\Prob(Y)$.
\begin{enumerate}
\item\label{part:fixed}
Fix any input family and numbers $0<q_\hbar\leq1$ with
$\hbar=o(q_\hbar)$. There exist filters with these exact success
probabilities for all sufficiently small $\hbar$ and
$\eta_\hbar\rightharpoonup\eta$ if and only if
\begin{equation}\label{eq:local-order}
 \liminf_{\hbar\to0}\frac{\nu_\hbar(U)}{q_\hbar}\geq\eta(U)
 \qquad\text{for every open }U\subset Y.
\end{equation}
The implication from attainability to \eqref{eq:local-order}
remains valid under the weaker assumption $\hbar^2=o(q_\hbar)$.
\item\label{part:limiting}
For $\mu\in\Prob(Y)$ and $q\in[0,1]$, an admissible protocol with
eventually positive success and
$\nu_\hbar\rightharpoonup\mu$, $q_\hbar\to q$,
$\eta_\hbar\rightharpoonup\eta$ exists if and only if
\[
 \mu\in\Pcal\quad\text{and}\quad q\eta\leq\mu.
\]
If $q>0$, any input family with $\nu_\hbar\rightharpoonup\mu$ can be used.
For $y\in Y$, consider all admissible protocols with eventually
positive success and $\eta_\hbar\rightharpoonup\delta_y$, without
requiring convergence of the input laws. The largest possible limit of
$q_\hbar$ is $\tau_\zeta(K_y)$. This limit is attained even
when the capacity is zero.
\end{enumerate}
In both parts the filters can be chosen as $f_\hbar\circ\Phi$ with
smooth $f_\hbar\colon\R^d\to[0,1]$. Necessity holds for arbitrary
$F_\hbar\in C(M,[0,1])$.
\end{maintheorem}

When $q=0$ in part~\ref{part:limiting}, a vanishing admixture in the
input allows any posterior limit. For a fixed input,
\eqref{eq:local-order} can still impose a restriction. In particular,
one family of coherent mixtures, independent of $y$, admits posterior
limit $\delta_y$ at $q_\hbar=\sqrt\hbar$ exactly for the pseudoheavy
fibers $K_y$ (Corollary~\ref{cor:prescribed}).
For the product spin POVM on $S^2\times S^2$ and a fixed map, the
equivalence in part~\ref{part:fixed} holds whenever $\log(1/q_{1/k})=o(k)$
(Proposition~\ref{prop:spin-success}). Under
(\ref{ax:povm})--(\ref{ax:product}) alone, sufficiency can fail at
$q_\hbar=\hbar$ (Remark~\ref{rem:success-scale}).

\subsection{Relation to previous work}\label{subsec:related}
For a symplectic quasi-state the restriction to functions of $\Phi$
is integration against one probability measure
\cite[proof of Lemma~3.2]{EP} (see also \cite[Lemma~1.12, arXiv v2]{DZ}).
For a partial quasi-state we obtain the upper envelope over $\Pcal$
using the representation of sublinear expectations
\cite[Chapter~I, Section~2]{Peng10}. This gives a common proof of
the support and capacity criteria in Section~\ref{sec:probability},
including the criterion for heaviness in \cite[Lemma~4.5]{KO}.

Polterovich \cite{Pol12} studied localization by quantizing a
partition of unity subordinate to an open cover. He proved a lower
bound on the systematic noise of the resulting POVM when each member
of the cover can be moved by a Hamiltonian diffeomorphism into a
common displaceable open set (see also \cite{Pol14,PR}). Here the
classical observables Poisson-commute. For coherent preparations
\cite{CP,LF}, we use the quasi-state to constrain the law of
$\Phi(x)$ at the randomly chosen center $x$. Theorems~\ref{main:spectral} and~\ref{main:classification}
identify the largest mass that such a law can assign to $y$ with
two optimal localization probabilities.

The mixtures in \eqref{eq:allowed-mixtures} form a convex family of
density operators (see \cite{BFZ}).
The operator $D_{\hbar,y}$ appears in joint spectral limits
\cite[proof of Theorem~17, arXiv v1]{PVN} and in the quadratic
pseudospectrum \cite[Section~II]{CLV}. The smallest
eigenvalue determines whether the low spectral subspace is nonzero.
Theorem~\ref{main:spectral} determines the weight that the prescribed
mixtures can place in this subspace.

For $q>0$, the order $q\eta\leq\mu$ means that $\eta$ has density
at most $1/q$ with respect to $\mu$. In the terminology of
\cite[Proposition~2.2(d)]{ACMtrim}, $\eta$ is a $(1-q)$-trimming of $\mu$.
Cascos and L\'opez-D\'iaz index trimmings by the retained fraction $q$.
For fixed $0<q\leq1$, the sets of trimmings of the empirical measures
converge almost surely in the Painlev\'e--Kuratowski sense to the set
of trimmings of the underlying law \cite[Theorem~12]{CLD}.
In Theorem~\ref{main:classification} the input laws need not converge
and the retained fraction can tend to zero. The key estimate in
Lemma~\ref{lem:domination} uses the noise operator of a fixed test
function and is independent of the derivatives of the filter.

Admissibility refers to a single involutive
map. On a positive-dimensional manifold, no choice of sets of density
operators, one for each $\hbar$, recovers $\zeta(F)$ for every
$F\in C(M,\R)$ as the upper limit of the supremum of
$\tr(\rho T_\hbar(F))$ over these sets. Indeed, such upper limits are
subadditive in $F$ and equal one for $F=1$, whereas $\zeta$ vanishes on
every member of a partition of unity with displaceable supports. The
relation between nonlinear quasi-states and Gleason's theorem for quantum
spin systems is discussed in \cite[Section~4]{EPZ}.

\section{Probability laws and fiber classification}\label{sec:probability}

\subsection{Quasi-states and the representing family}
Let $(M,\omega)$ be a closed symplectic manifold. For a compact space $X$
we write $C(X)=C(X,\R)$. Following
\cite[Definition~2.1]{KO}, a
\defterm{partial symplectic quasi-state} is a functional
$\zeta\colon C(M)\to\R$ satisfying the following axioms.
\begin{enumerate}
\renewcommand{\labelenumi}{\textup{(QS\arabic{enumi})}}
\renewcommand{\theenumi}{QS\arabic{enumi}}
\item\label{ax:normalization} \defterm{Normalization}.
For every constant $c\in\R$, one has $\zeta(c)=c$.
\item\label{ax:homogeneity} \defterm{Positive homogeneity}.
For every $\lambda\geq0$ and $F\in C(M)$, one has
$\zeta(\lambda F)=\lambda\zeta(F)$.
\item\label{ax:invariance} \defterm{Hamiltonian invariance}.
For every Hamiltonian diffeomorphism $\varphi$ and $F\in C(M)$, one has
$\zeta(F\circ\varphi)=\zeta(F)$.
\item\label{ax:vanishing} \defterm{Vanishing}.
If the support of $F\in C(M)$ can be displaced from itself by a
Hamiltonian diffeomorphism, then $\zeta(F)=0$.
\item\label{ax:subadditivity} \defterm{Commuting subadditivity}.
If $F,G\in C^\infty(M)$ satisfy $\{F,G\}_\omega=0$, then
$\zeta(F+G)\leq\zeta(F)+\zeta(G)$.
\item\label{ax:stability} \defterm{Stability}.
For all $F,G\in C(M)$, one has
\[
 \min_M(F-G)\leq\zeta(F)-\zeta(G)\leq\max_M(F-G).
\]
\end{enumerate}
Stability implies \defterm{monotonicity}, that is,
$\zeta(F)\leq\zeta(G)$ whenever $F\leq G$. It also implies
the Lipschitz bound $|\zeta(F)-\zeta(G)|\leq\norm{F-G}_\infty$ and
$\zeta(F+c)=\zeta(F)+c$ for constants $c$. Neither additivity nor the
identity $\zeta(-F)=-\zeta(F)$ is assumed.

Proposition~\ref{prop:representation}, Theorem~\ref{thm:classification},
and Proposition~\ref{prop:tau} use only (\ref{ax:normalization}),
(\ref{ax:homogeneity}),
(\ref{ax:subadditivity}), and (\ref{ax:stability}). We use vanishing
for the partition of unity argument in Section~\ref{subsec:related}.
Hamiltonian invariance is part of the definition but is not needed
for these three results.

Fix a smooth \defterm{involutive} map $\Phi\colon M\to\R^d$, that is,
$\{\Phi_i,\Phi_j\}_\omega=0$ for all $i$ and $j$. Its image $Y=\Phi(M)$
is a compact metric space, but need not be a manifold. Write
$K_y=\Phi^{-1}(y)$ for the fiber over $y\in Y$. On $C(Y)$ define
\begin{equation}\label{eq:p}
 p(a)=\zeta(a\circ\Phi),\qquad a\in C(Y).
\end{equation}

Write $\Prob(Y)$ for the Borel probability measures on $Y$ and
$\mu(a)=\int_Y a\,d\mu$. We identify $\Prob(C)$, for closed
$C\subset Y$, with the measures in $\Prob(Y)$ concentrated on $C$.
We use the weak-$*$ topology on finite signed measures on $Y$, regarded
as elements of the dual of $C(Y)$. Thus $\mu_n\rightharpoonup\mu$ means
that $\mu_n(a)\to\mu(a)$ for every $a\in C(Y)$. In this topology
$\Prob(Y)$ is compact and metrizable.

\begin{proposition}\label{prop:representation}
The family
\begin{equation}\label{eq:P}
 \Pcal=\Pcal_{\zeta,\Phi}=\left\{\,\mu\in\Prob(Y)
 \;\middle|\;\mu(a)\leq p(a)\text{ for every }a\in C(Y)\,\right\}
\end{equation}
is nonempty, convex, and weak-$*$ compact. For every $a\in C(Y)$,
\begin{equation}\label{eq:representation}
 p(a)=\max_{\mu\in\Pcal}\mu(a).
\end{equation}
\end{proposition}
\begin{proof}
If $a$ and $b$ are restrictions to $Y$ of polynomials on $\R^d$, then
$a\circ\Phi$ and $b\circ\Phi$ are smooth and Poisson-commute by the
chain rule, so $p(a+b)\leq p(a)+p(b)$ by commuting subadditivity
(\ref{ax:subadditivity}). Such restrictions are dense in $C(Y)$ by the
Stone--Weierstrass theorem, and $p$ is $1$-Lipschitz for the uniform
norm by stability (\ref{ax:stability}). Hence the inequality holds for
all $a,b\in C(Y)$, and $p$ is sublinear by positive homogeneity
(\ref{ax:homogeneity}). Stability and normalization
(\ref{ax:normalization}) also make $p$ monotone with $p(c)=c$ for
every constant $c$.

The representation theorem for sublinear expectations
\cite[Chapter~I, Section~2, Theorem~2.1]{Peng10} provides, for each
$a\in C(Y)$, a positive normalized linear functional $\ell\leq p$
with $\ell(a)=p(a)$. By the Riesz representation theorem, $\ell$
is integration against a probability measure, which lies in $\Pcal$.
Thus $\Pcal$ is nonempty and satisfies \eqref{eq:representation}.
Its defining inequalities make it a weak-$*$ closed convex subset of
the compact space $\Prob(Y)$.
\end{proof}

We call $\Pcal$ the \defterm{representing family} of $\zeta$ and $\Phi$,
and omit the subscripts when $\zeta$ and $\Phi$ are fixed.

\subsection{Classification and capacity}
Let $K\subset M$ be nonempty and closed. Recall from
Section~\ref{subsec:main} that, following \cite{EP09,KO}, $K$ is heavy if
$\zeta(F)\geq\min_KF$ for every $F\in C(M)$ and superheavy if
$\zeta(F)\leq\max_KF$ for every $F\in C(M)$. It is pseudoheavy if for
every open neighborhood $U$ of $K$ there is $F\in C(M)$ with
$\supp F\subset U$ and $\zeta(F)>0$.

\begin{theorem}\label{thm:classification}
Let
\[
 S=\overline{\bigcup_{\mu\in\Pcal}\supp\mu}.
\]
There exists $\mu_*\in\Pcal$ with $\supp\mu_*=S$. For every nonempty
closed $C\subset Y$, write $K_C=\Phi^{-1}(C)$. Then
\begin{align*}
 K_C\text{ is pseudoheavy}&\quad\Longleftrightarrow\quad C\cap S\ne\varnothing,\\
 K_C\text{ is heavy}&\quad\Longleftrightarrow\quad\Pcal\cap\Prob(C)\ne\varnothing,\\
 K_C\text{ is superheavy}&\quad\Longleftrightarrow\quad S\subset C.
\end{align*}
In particular, for every $y\in Y$,
\begin{align}
 K_y\text{ is pseudoheavy}&\quad\Longleftrightarrow\quad y\in S,
                                                        \label{eq:pseudo}\\
 K_y\text{ is heavy}&\quad\Longleftrightarrow\quad\delta_y\in\Pcal,
                                                        \label{eq:heavy}\\
 K_y\text{ is superheavy}&\quad\Longleftrightarrow\quad\Pcal=\{\delta_y\}.
                                                        \label{eq:super}
\end{align}
\end{theorem}
\begin{proof}
We prove the three equivalences and then construct $\mu_*$.
Every neighborhood of $K_C$ contains the preimage of a neighborhood of
$C$. Indeed, for open $U\supset K_C$ the set
\[
 O=Y\setminus\Phi(M\setminus U)
\]
is open because $M\setminus U$ is compact. It contains $C$ and
satisfies $\Phi^{-1}(O)\subset U$.

Suppose $C\cap S\ne\varnothing$, let $U\supset K_C$ be open, and let
$O$ be as above. Then $O$ meets the support of some
$\mu\in\Pcal$, so there is a nonnegative continuous cutoff $a$
supported in $O$ with $\mu(a)>0$. The function $a\circ\Phi$ is supported
in $U$, and $\zeta(a\circ\Phi)=p(a)\geq\mu(a)>0$ because
$\mu\in\Pcal$. Hence $K_C$ is pseudoheavy.
Conversely, if $C\cap S=\varnothing$, choose an open $O\supset C$
disjoint from $S$. For $F\in C(M)$ supported in $\Phi^{-1}(O)$, choose
$a\in C(Y)$ with $0\leq a\leq1$, supported in $O$ and equal to $1$ on
the compact set $\Phi(\supp F)$. Every measure in $\Pcal$ is supported
in $S$, so $p(a)=0$, and by monotonicity and positive homogeneity
(\ref{ax:homogeneity}),
\[
 \zeta(F)\leq\norm{F}_\infty p(a)=0.
\]
So $K_C$ is not pseudoheavy.

For the other two equivalences we squeeze an arbitrary $F\in C(M)$
between pullbacks of functions on $Y$.
Fix $\varepsilon>0$ and write $m=\min_{K_C}F$. Applying the
neighborhood construction above to $U=\{F>m-\varepsilon\}$, we obtain
an open $O\supset C$ with $\Phi^{-1}(O)\subset U$. Choose
$\chi\in C(Y)$ with $0\leq\chi\leq1$, $\chi|_C=1$, and
$\supp\chi\subset O$. The function
$a=(1-\chi)\min_MF+\chi(m-\varepsilon)$ satisfies $a|_C=m-\varepsilon$
and $a\circ\Phi\leq F$, because $F>m-\varepsilon$ on $\Phi^{-1}(O)$ and
$\chi\circ\Phi$ vanishes elsewhere. The same construction applied to
$-F$ produces $b\in C(Y)$ with $F\leq b\circ\Phi$ and
$b|_C=\max_{K_C}F+\varepsilon$.

If $\mu\in\Pcal\cap\Prob(C)$, the lower bound and monotonicity give
\[
 \zeta(F)\geq p(a)\geq\mu(a)=\min_{K_C}F-\varepsilon.
\]
Letting $\varepsilon\downarrow0$ proves heaviness. Conversely, let
$K_C$ be heavy, and let $r=\dist(\cdot,C)$, a nonnegative continuous
function on $Y$ that vanishes exactly on $C$. Since $-r\circ\Phi$
vanishes on $K_C$, heaviness gives $p(-r)\geq0$, and by
\eqref{eq:representation} there is $\mu\in\Pcal$ with
$\mu(-r)=p(-r)$. Then $\mu(r)\leq0$, so $\mu$ is concentrated on $C$.

If $S\subset C$, every $\mu\in\Pcal$ is supported in $C$, and the upper
bound gives
\[
 \zeta(F)\leq p(b)=\max_{K_C}F+\varepsilon.
\]
Letting $\varepsilon\downarrow0$, we see that $K_C$ is superheavy.
Conversely, let $K_C$ be superheavy. With $r$ as above,
$\mu(r)\leq p(r)\leq\max_{K_C}(r\circ\Phi)=0$ for every $\mu\in\Pcal$,
so every such $\mu$ is concentrated on $C$, and $S\subset C$. Taking
$C=\{y\}$ proves \eqref{eq:pseudo}--\eqref{eq:super}.

It remains to construct $\mu_*$. Since $\Pcal$ is compact and
metrizable, it contains a weak-$*$ dense sequence $(\mu_j)_{j\geq1}$, and
$\mu_*=\sum_{j\geq1}2^{-j}\mu_j$ lies in $\Pcal$ by the defining
inequalities of $\Pcal$.
Since $\mu_*\geq 2^{-j}\mu_j$, each $\mu_j$ is supported in $\supp\mu_*$.
The distance to $\supp\mu_*$ therefore has zero integral under each
$\mu_j$ and, by weak-$*$ density, under every $\mu\in\Pcal$.
Thus $S\subset\supp\mu_*$. The reverse inclusion follows from $\mu_*\in\Pcal$.
\end{proof}

Since a probability measure has nonempty support, $S\ne\varnothing$, and
\eqref{eq:pseudo} recovers the existence of a pseudoheavy fiber
\cite[Theorem~1.7]{KO}. The superheavy characterization also shows that
$\Phi^{-1}(S)$ is the smallest superheavy set of the form $\Phi^{-1}(C)$
with $C\subset Y$ closed.

For a smooth map $F=(F_1,\ldots,F_m)\colon M\to\R^m$ whose components
need not Poisson-commute, Dickstein obtains a pseudoheavy preimage of
a closed ball under a one-sided Poisson bracket bound, normalization,
monotonicity and vanishing \cite[Theorem~1.10]{Dickstein}. The radius
is bounded by a constant depending only on $m$ and the bracket bound,
times $\max_{i,j}\norm{\{F_i,F_j\}_\omega}_\infty^{1/2}$.
See also \cite{DGPZ} for an approach using ideal-valued measures.

The \defterm{capacity} of a closed subset $X\subset M$ is
\[
 \tau_\zeta(X)
 =\inf\left\{\,\zeta(f)
 \;\middle|\; f\in C(M),\ 0\leq f\leq1,\ f|_X=1\,\right\}.
\]
\begin{proposition}\label{prop:tau}
For every closed $C\subset Y$, one has
\begin{equation}\label{eq:tau}
 \tau_\zeta(\Phi^{-1}(C))=\max_{\mu\in\Pcal}\mu(C).
\end{equation}
In particular, $\tau_\zeta(K_y)=\max_{\mu\in\Pcal}\mu(\{y\})$. For
nonempty closed $C$, the set $K_C$ is heavy if and only if
$\tau_\zeta(K_C)=1$, and it is pseudoheavy whenever $\tau_\zeta(K_C)>0$.
\end{proposition}
\begin{proof}
Write $\tau=\tau_\zeta(\Phi^{-1}(C))$. If $C=\varnothing$, both sides
of \eqref{eq:tau} vanish, since $f=0$ is allowed in the defining
infimum. Suppose $C\ne\varnothing$.

Take $f\in C(M)$ with $0\leq f\leq1$ and $f|_{\Phi^{-1}(C)}=1$, and fix
$0<\varepsilon<1$. The open set $U=\{f>1-\varepsilon\}$ contains
$\Phi^{-1}(C)$. As in the proof of Theorem~\ref{thm:classification},
there is an open $O\supset C$ with $\Phi^{-1}(O)\subset U$. Choose
$a\in C(Y)$ with $0\leq a\leq1$, $a|_C=1$, and $\supp a\subset O$. Then
$(1-\varepsilon)a\circ\Phi\leq f$, so monotonicity and positive
homogeneity (\ref{ax:homogeneity}) give, for every $\mu\in\Pcal$,
\[
 \zeta(f)\geq(1-\varepsilon)p(a)\geq(1-\varepsilon)\mu(a)
 \geq(1-\varepsilon)\mu(C).
\]
Taking the infimum over $f$ and letting $\varepsilon\downarrow0$ gives
$\tau\geq\mu(C)$ for every $\mu\in\Pcal$.

Conversely, the functions $a_n=\max\{0,1-n\dist(\cdot,C)\}$ decrease
pointwise to $\mathbf1_C$, and each $a_n\circ\Phi$ is allowed in the
infimum defining $\tau$. By \eqref{eq:representation} there is
$\mu_n\in\Pcal$ with $\mu_n(a_n)=p(a_n)\geq\tau$. Choose a subsequence
$\mu_{n_j}\rightharpoonup\mu\in\Pcal$. Fix $m$. For all $j$ with
$n_j\geq m$, we have $\mu_{n_j}(a_m)\geq\mu_{n_j}(a_{n_j})\geq\tau$.
Letting $j\to\infty$ gives $\mu(a_m)\geq\tau$. Now let $m\to\infty$.
Dominated convergence gives $\mu(C)\geq\tau$, so the maximum in
\eqref{eq:tau} is attained at $\mu$.

The maximum equals $1$ exactly when some member of $\Pcal$ is
concentrated on $C$, which by Theorem~\ref{thm:classification} means
that $K_C$ is heavy. If $\tau>0$, the support of a maximizing measure
meets $C$, so $C\cap S\ne\varnothing$ and $K_C$ is pseudoheavy.
\end{proof}

\subsection{Constructing representing families}\label{sec:examples}
Recall from \eqref{eq:super} that $K_y$ is superheavy for $\zeta$ if and
only if $\Pcal_{\zeta,\Phi}=\{\delta_y\}$.

\begin{proposition}\label{prop:Qsource}
The following hold.
\begin{enumerate}
\item\label{part:mixture}
Let $y_1,\ldots,y_N\in Y$, and let $\zeta_1,\ldots,\zeta_N$ be partial
symplectic quasi-states such that $K_{y_i}$ is $\zeta_i$-superheavy.
For weights $w_i\geq0$ with $\sum_iw_i=1$, the functional
$\zeta=\sum_iw_i\zeta_i$ is a partial symplectic quasi-state, and
\[
 \Pcal_{\zeta,\Phi}=\Bigl\{\sum_iw_i\delta_{y_i}\Bigr\}.
\]
\item\label{part:any-law}
Let $C\subset Y$ be nonempty and closed, and suppose
that for every $y\in C$ there is a partial symplectic quasi-state for
which $K_y$ is superheavy. Then for every $\lambda\in\Prob(C)$ there is
a partial symplectic quasi-state $\zeta$ with
$\Pcal_{\zeta,\Phi}=\{\lambda\}$.
\end{enumerate}
\end{proposition}
\begin{proof}
Finite convex combinations and pointwise limits of partial symplectic
quasi-states satisfy all six axioms. For part~\ref{part:mixture},
$\Pcal_{\zeta_i,\Phi}=\{\delta_{y_i}\}$ by
Theorem~\ref{thm:classification}, so \eqref{eq:representation} gives
$\zeta_i(a\circ\Phi)=a(y_i)$ for every $a\in C(Y)$. Hence
$\zeta(a\circ\Phi)=\lambda(a)$ with $\lambda=\sum_iw_i\delta_{y_i}$.
Every $\mu\in\Pcal_{\zeta,\Phi}$ then satisfies $\mu(a)\leq\lambda(a)$
and $\mu(-a)\leq\lambda(-a)$ for all $a$, so $\mu=\lambda$.

For part~\ref{part:any-law}, choose finitely supported
$\lambda_n\in\Prob(C)$ with $\lambda_n\rightharpoonup\lambda$. By
part~\ref{part:mixture} there are partial symplectic quasi-states $\xi_n$ with
$\xi_n(a\circ\Phi)=\lambda_n(a)$ for every $a\in C(Y)$. They are
$1$-Lipschitz by stability and satisfy
$|\xi_n(F)|\leq\norm{F}_\infty$, so a diagonal subsequence converges on
a countable dense subset of $C(M)$ and hence on all of $C(M)$. The
limit $\zeta$ is a partial symplectic quasi-state with
$\zeta(a\circ\Phi)=\lambda(a)$, and $\Pcal_{\zeta,\Phi}=\{\lambda\}$ as
before. We take a limit instead of an integral over $y$ because the
chosen functionals need not depend measurably on $y$.
\end{proof}

In part~\ref{part:mixture} of Proposition~\ref{prop:Qsource}, take two distinct
values $y_1,y_2$ with weights $w,1-w$, where $0<w<1$. Then
$\Pcal=\{w\delta_{y_1}+(1-w)\delta_{y_2}\}$. Both fibers are
pseudoheavy, their union is superheavy, and no fiber is heavy.
For $w=1/2$ these are the conclusions of \cite[Proposition~3.1]{KO}.
By \eqref{eq:tau}, the capacities of $K_{y_1}$ and $K_{y_2}$ are $w$
and $1-w$, respectively.

The pointwise supremum of a nonempty family of partial symplectic
quasi-states is again a partial symplectic quasi-state. Indeed, their
values at $F$ lie between $\min_M F$ and $\max_M F$, and the six axioms
pass to the supremum. Let $C$ be as in part~\ref{part:any-law} of
Proposition~\ref{prop:Qsource}, and let $\mathcal Q\subset\Prob(C)$ be
nonempty, convex, and weak-$*$ compact. For each $\lambda\in\mathcal Q$
that part provides a partial symplectic quasi-state
$\zeta_\lambda$ with $\Pcal_{\zeta_\lambda,\Phi}=\{\lambda\}$. Then
$\widehat\zeta=\sup_{\lambda\in\mathcal Q}\zeta_\lambda$ satisfies
$\widehat\zeta(a\circ\Phi)=\max_{\lambda\in\mathcal Q}\lambda(a)$, and
$\Pcal_{\widehat\zeta,\Phi}=\mathcal Q$ by strict separation. Thus every
such $\mathcal Q$ is a representing family. For $\mathcal Q=\Prob(C)$
every fiber over $C$ is heavy.
In particular, for the same two distinct values as above,
$\max(\zeta_1,\zeta_2)$ has representing family
$\Prob(\{y_1,y_2\})$. Each of the two fibers is then heavy and
neither is superheavy. The two-point mixture and the maximum
have exactly the same pseudoheavy fibers.

\begin{example}[A continuum of pseudoheavy fibers with zero capacity]\label{ex:countable}
Let $M=S^2\times S^2$ carry the product of the standard area forms,
each normalized to total area one. For $n_i=(x_i,y_i,z_i)\in S^2$
put
\[
 \Phi_1(n_1,n_2)=(J,H^1)=(z_1+z_2,n_1\cdot n_2).
\]
The flow of $J$ rotates both spheres about the vertical axis at
the same speed and preserves $H^1$. Thus $\Phi_1$ is involutive.
In this example $d$ indexes fibers. Put
$L_d=\Phi_1^{-1}(0,d)$ and $Y_1=\Phi_1(M)$. For every
$d\in\Ical=[-1,-1/2]$ there is a partial symplectic quasi-state $\zeta_d$
for which $L_d$ is superheavy. For the anti-diagonal sphere $L_{-1}$,
see \cite[Example~1.21]{EP09}. For the tori $L_d$ with $-1<d\leq-1/2$,
see \cite[Section~23.2]{FOOO19}. The description of these fibers in
terms of $(J,H^1)$ is given in \cite[Section~1.2]{KO}.

Let $\lambda$ be the probability measure on $\Ical$ with density $2$
with respect to Lebesgue measure, and regard $\lambda$ as a measure on
$\{0\}\times\Ical\subset Y_1$.
By part~\ref{part:any-law} of Proposition~\ref{prop:Qsource}, applied to
$C=\{0\}\times\Ical$ and $\lambda$, there is a partial symplectic
quasi-state $\zeta$ satisfying
\[
 \Pcal_{\zeta,\Phi_1}=\{\lambda\},\qquad
 \supp\lambda=\{0\}\times\Ical.
\]
By Theorem~\ref{thm:classification}, every $L_d$ with $d\in\Ical$ is
$\zeta$-pseudoheavy. The measure $\lambda$ is nonatomic,
so by Proposition~\ref{prop:tau},
\[
 \tau_\zeta(\Phi_1^{-1}(y))=0\qquad\text{for every }y\in Y_1.
\]
In particular, no fiber is heavy, although every neighborhood of a
pseudoheavy value has positive $\lambda$-measure.
\end{example}

Mak, Sun, and Varolg\"une\c{s} prove that heavy fibers exist for the
homogenized spectral functional of every nonzero idempotent in quantum
cohomology, in their Floer-theoretic setting
\cite[Remark~1.2, Corollary~1.9]{MSV}.
In their setting, the absence of a heavy fiber in
Example~\ref{ex:countable} rules out such a realization of $\zeta$.

\section{Spectral localization of coherent mixtures}\label{sec:quantum}

Let $\zeta$ be a partial symplectic quasi-state on $M$ and let
$\Phi\colon M\to\R^d$ be smooth and involutive, with $Y=\Phi(M)$ and
$K_y=\Phi^{-1}(y)$. Recall from \eqref{eq:p}--\eqref{eq:representation}
that
\begin{gather*}
 \Pcal=\left\{\,\mu\in\Prob(Y)\;\middle|\;
 \mu(a)\leq p(a)\text{ for every }a\in C(Y)\,\right\},\\
 p(a)=\zeta(a\circ\Phi)=\max_{\mu\in\Pcal}\mu(a),
\end{gather*}
and from Theorem~\ref{thm:classification} that
$S=\overline{\bigcup_{\mu\in\Pcal}\supp\mu}$ is the support of some
$\mu_*\in\Pcal$.

\subsection{Standing assumptions}\label{subsec:assumptions}
Throughout, $\hbar$ ranges over a fixed sequence of positive
quantization parameters tending to zero, and we assume the following.
\begin{enumerate}
\renewcommand{\labelenumi}{\textup{(Q\arabic{enumi})}}
\renewcommand{\theenumi}{Q\arabic{enumi}}
\item\label{ax:povm} \defterm{Coherent POVM}.
For each $\hbar$ there are a finite-dimensional Hilbert space
$\mathcal H_\hbar$, a normalized POVM $G_\hbar$ on the Borel sets of
$M$, and rank-one orthogonal projectors $\Pi_{\hbar,x}$ depending
continuously on $x\in M$. Normalization means $G_\hbar(M)=I$. Write
\[
 T_\hbar(F)=\int_M F\,dG_\hbar,\qquad
 B_\hbar F(x)=\tr(\Pi_{\hbar,x}T_\hbar(F)).
\]
\item\label{ax:berezin} \defterm{Berezin transform}.
For every smooth $F$, one has $\norm{B_\hbar F-F}_\infty=O_F(\hbar)$.
\item\label{ax:product} \defterm{Product estimate}.
For all smooth $F,G$, one has
\[
 \norm{T_\hbar(F)T_\hbar(G)-T_\hbar(FG)}=O_{F,G}(\hbar).
\]
\end{enumerate}
Since $B_\hbar$ is positive and unital, $\norm{B_\hbar F}_\infty\leq\norm{F}_\infty$,
and by uniform approximation with smooth functions,
$\norm{B_\hbar F-F}_\infty\to0$ for every continuous $F$.
For this convergence, an error tending to zero in (\ref{ax:berezin})
suffices. We use the rates in (\ref{ax:berezin}) and (\ref{ax:product})
to prescribe shrinking spectral windows and vanishing success
probabilities. The symplectic information enters through the preparation
constraint \eqref{eq:allowed-mixtures}.

Assumptions (\ref{ax:povm})--(\ref{ax:product}) do not involve the
symplectic form, and the following commuting model also satisfies them.
Let $(\chi_i)$ be a partition of unity subordinate to a finite cover of $M$
by sets of diameter at most $\hbar$ in a fixed Riemannian metric, and choose
a point $x_i$ in each set. On the space with orthonormal basis $(e_i)$ put
\[
 G_\hbar(B)=\sum_i\mathbf1_B(x_i)\,|e_i\rangle\langle e_i|,\qquad
 \Pi_{\hbar,x}=|\xi_x\rangle\langle\xi_x|,\qquad
 \xi_x=\sum_i\sqrt{\chi_i(x)}\,e_i.
\]
Then $T_\hbar(F)=\sum_iF(x_i)|e_i\rangle\langle e_i|$, so
$T_\hbar(F)T_\hbar(G)=T_\hbar(FG)$, and for smooth $F$
\[
 |B_\hbar F(x)-F(x)|\leq\sum_i\chi_i(x)|F(x_i)-F(x)|
 \leq\hbar\operatorname{Lip}(F).
\]
For necessity in Theorem~\ref{main:classification}, unitality,
positivity and the product estimate suffice.
All three assumptions hold for the standard K\"ahler quantization of
$S^2\times S^2$ with $\hbar=1/k$ \cite[Section~2]{CP}.
Section~\ref{subsec:spin-povm} describes it by spin coherent states.

Measuring $G_\hbar$ and recording only the value of $\Phi$ defines the
POVM $E_\hbar$. The outcome law of a state with density operator $\rho$
is $\nu_{\rho,\hbar}$, where
\begin{equation}\label{eq:E}
 E_\hbar=\Phi_*G_\hbar,\qquad
 \nu_{\rho,\hbar}(B)=\tr(\rho E_\hbar(B))
 \quad\text{for Borel }B\subset Y.
\end{equation}
In particular, for every $\hbar$ and every bounded Borel $a$,
\begin{equation}\label{eq:outcome-moment}
 \nu_{\rho,\hbar}(a)=\tr(\rho T_\hbar(a\circ\Phi)).
\end{equation}
See \cite[Section~9.4]{PR} for the POVM framework.
A \defterm{coherent mixture} is a density operator
$\rho_\hbar=\int_M \Pi_{\hbar,x}\,d\lambda_\hbar(x)$ with
$\lambda_\hbar\in\Prob(M)$. The mixture is prepared by drawing $x$ from
$\lambda_\hbar$ and preparing the coherent state $\Pi_{\hbar,x}$. At finite $\hbar$, the coherent state centered
at $x$ can return values other than $\Phi(x)$, so the outcome law of
the mixture can differ from $\Phi_*\lambda_\hbar$.

\subsection{Spin coherent states}\label{subsec:spin-povm}
For a positive integer $k$, let
$\mathbf S=(\mathbf S_1,\mathbf S_2,\mathbf S_3)$ be the
angular-momentum operators in the $(k+1)$-dimensional spin-$k/2$
representation. For $n\in S^2$, let $|n,k\rangle$ be a unit eigenvector
of $n\cdot\mathbf S$ with maximal eigenvalue $k/2$, and put
\[
 \Pi_{k,n}=|n,k\rangle\langle n,k|,\qquad
 G_k(dx)=(k+1)\Pi_{k,x}\frac{d\Omega(x)}{4\pi},
\]
where $d\Omega$ is the usual sphere area measure, of total mass $4\pi$.
By rotation covariance and irreducibility $G_k(S^2)$ is scalar, and its trace
is $k+1$. Thus $G_k$ is normalized.
In the symmetric tensor realization of spin $k/2$, the vector
$|n,k\rangle$ is the $k$th tensor power of the spin-$1/2$ vector at $n$,
up to phase. The squared overlap for spin $1/2$ is $(1+n\cdot x)/2$, so
\begin{equation}\label{eq:spin-overlap}
 |\langle n,k\mid x,k\rangle|^2=\left(\frac{1+n\cdot x}{2}\right)^k,
 \qquad n,x\in S^2.
\end{equation}
On $S^2\times S^2$ we take $\hbar=1/k$, the POVM $G_k\otimes G_k$ and
the projectors $\Pi_{k,n}\otimes\Pi_{k,n'}$, and for bounded Borel $F$
we write
\[
 T_k(F)=\int_{S^2\times S^2}F\,d(G_k\otimes G_k).
\]

\subsection{What the preparation constraint determines}
For any $\lambda\in\Prob(M)$ write
$\rho_\hbar^\lambda=\int_M\Pi_{\hbar,x}\,d\lambda(x)$, and recall from
\eqref{eq:allowed-mixtures} that
\[
 \mathcal A_\hbar=
 \{\rho_\hbar^\lambda\mid\lambda\in\Prob(M),\ \Phi_*\lambda\in\Pcal\}.
\]
Given a continuous real $a$ on $Y$, we have
\begin{equation}\label{eq:center-comparison}
 \left|\tr(\rho_\hbar^\lambda T_\hbar(a\circ\Phi))
              -(\Phi_*\lambda)(a)\right|
 \leq\norm{B_\hbar(a\circ\Phi)-a\circ\Phi}_\infty.
\end{equation}
Every $\mu\in\Prob(Y)$ admits a lift $\lambda\in\Prob(M)$, that is,
$\Phi_*\lambda=\mu$.
Indeed, the image of $\Phi_*$ is compact and convex and contains
every point mass. Thus \eqref{eq:representation} gives
\begin{equation}\label{eq:recover-zeta}
 \lim_{\hbar\to0}\max_{\rho\in\mathcal A_\hbar}
       \tr(\rho T_\hbar(a\circ\Phi))=\zeta(a\circ\Phi).
\end{equation}
In particular, the same sets of states recover all the values of
$\zeta$ on functions of this one map. Changing $\Phi$ may change
these sets, as the partition of unity argument in
Section~\ref{subsec:related} requires.

\begin{definition}\label{def:admissible}
A preparation family $(\rho_\hbar)$ of density operators is
\defterm{admissible} if every weak cluster point of its outcome laws
$\nu_{\rho_\hbar,\hbar}$ belongs to $\Pcal$.
\end{definition}
By compactness of $\Prob(Y)$, this holds if and only if
\[
 \limsup_{\hbar\to0}\nu_{\rho_\hbar,\hbar}(a)\leq p(a)
 \quad\text{for every }a\in C(Y).
\]
Admissibility does not require the outcome laws to converge.

It follows from \eqref{eq:center-comparison} and compactness of
$\Pcal$ that every family with $\rho_\hbar\in\mathcal A_\hbar$
is admissible.

\begin{proposition}[Realization and detection]\label{thm:quantum}
The following hold.
\begin{enumerate}
\item\label{part:realization}
Every $\mu\in\Pcal$ is the weak limit of the outcome laws of an
admissible family of coherent mixtures.
\item\label{part:detect-pseudo}
For $y\in Y$, the fiber $K_y$ is pseudoheavy if and only if some
admissible family $(\rho_\hbar)$ satisfies
\[
 \liminf_{\hbar\to0}\nu_{\rho_\hbar,\hbar}(V)>0
 \quad\text{for every open }V\ni y.
\]
If the outcome laws of an admissible family converge to the measure
$\mu_*$ of Theorem~\ref{thm:classification}, then this one family
satisfies the condition for every $y\in S$.
\item\label{part:detect-heavy}
For $y\in Y$, the fiber $K_y$ is heavy if and only if the outcome laws of
some admissible family converge to $\delta_y$, and superheavy if and only
if those of every admissible family converge to $\delta_y$.
\end{enumerate}
\end{proposition}
\begin{proof}
For part~\ref{part:realization}, fix one lift $\lambda$ of $\mu$.
Then $\nu_{\rho_\hbar^\lambda,\hbar}\rightharpoonup\mu$ by
\eqref{eq:center-comparison}.

For part~\ref{part:detect-pseudo}, take an admissible family whose
outcome laws converge to $\mu_*$, which exists by
part~\ref{part:realization}, and recall that $\supp\mu_*=S$.
For every $y\in S$ and every open $V\ni y$,
the portmanteau inequality for open sets gives
$\liminf_{\hbar\to0}\nu_{\rho_\hbar,\hbar}(V)\geq\mu_*(V)>0$.
If $y\notin S$, choose a continuous $0\leq a\leq1$ that equals one on an
open neighborhood $V$ of $y$ and vanishes on $S$. Every member of $\Pcal$
is supported in $S$. Hence $p(a)=0$, and for any admissible preparation
$0\leq\nu_{\rho_\hbar,\hbar}(V)\leq\nu_{\rho_\hbar,\hbar}(a)\to0$.
Together with \eqref{eq:pseudo}, these two cases prove the criterion for
pseudoheaviness.

For part~\ref{part:detect-heavy}, a family whose outcome laws converge
to $\delta_y$ is admissible if and only if $\delta_y\in\Pcal$, and in
that case one exists by part~\ref{part:realization}. The criterion for
heaviness follows from \eqref{eq:heavy}. If $\Pcal=\{\delta_y\}$, the
outcome laws of every
admissible preparation have $\delta_y$ as their only cluster point and
hence converge to it by compactness. Conversely, if all such laws converge
to $\delta_y$, realizing each $\mu\in\Pcal$ gives $\Pcal=\{\delta_y\}$.
The criterion for superheaviness now follows from
\eqref{eq:super}.
\end{proof}

The neighborhoods in the detection criterion are fixed as $\hbar\to0$,
and in general they cannot be replaced by the point $y$ itself. In
Example~\ref{ex:countable}, the outcome laws of every admissible family
converge to the nonatomic measure $\lambda$. Since $\{y\}$ is closed,
the portmanteau inequality gives
$\limsup_{\hbar\to0}\nu_{\rho_\hbar,\hbar}(\{y\})\leq
\lambda(\{y\})=0$, even at a pseudoheavy value $y$.
The restriction to admissible preparations is also essential.
Without it, take any $\mu\in\Prob(Y)$ and a fixed lift $\lambda$.
By \eqref{eq:center-comparison} the outcome laws of $\rho_\hbar^\lambda$
converge to $\mu$. Taking $\mu=\delta_y$ would make every fiber
pass the test for heaviness.

\subsection{Spectral probabilities}
Related results on partial Bergman kernels concern regular levels
\cite[Theorem~2]{ZZreg} and smoothed spectral densities near Morse
critical points \cite[Theorem~1.2]{ZZcrit}. Here the classical
function $|\Phi-y|^2$ is critical on the entire fiber $K_y$.
We estimate detection probabilities by two moments.

Recall from \eqref{eq:spectral-window} that
\[
 D_{\hbar,y}=\sum_{j=1}^d(T_\hbar(\Phi_j)-y_j I)^2,\qquad
 P_{\hbar,y}(r)=\mathbf1_{[0,r]}(D_{\hbar,y}).
\]
Over $\rho\in\mathcal A_\hbar$ the detection probability
$\tr(\rho P_{\hbar,y}(r))$ has maximum $M_\hbar(y,r)$ and minimum
$m_\hbar(y,r)$.
Let $g_y=|\Phi-y|^2$ and write $D=D_{\hbar,y}$. The product estimate
and normalization give
\begin{equation}\label{eq:spectral-symbol}
 D=T_\hbar(g_y)+O_y(\hbar),\qquad
 D^2=T_\hbar(g_y^2)+O_y(\hbar)
\end{equation}
in operator norm. Indeed, $\norm{T_\hbar(F)}\leq\norm{F}_\infty$
for real $F$, so the first error remains of order $\hbar$ on
squaring. Hence for a coherent center $x$,
\begin{equation}\label{eq:coherent-d}
 \begin{aligned}
 \tr(\Pi_{\hbar,x}D)&=g_y(x)+O_y(\hbar),\\
 \tr\bigl(\Pi_{\hbar,x}(D-g_y(x)I)^2\bigr)&=O_y(\hbar)
 \end{aligned}
\end{equation}
uniformly in $x$, by (\ref{ax:berezin}). We shall use the first
estimate on $K_y$ and the second away from it.

\begin{proof}[Proof of Theorem~\ref{main:spectral}]
We bound the detection probability at a single center and then integrate
over the centers. Put $p_{\hbar,r}(x)=\tr(\Pi_{\hbar,x}P_{\hbar,y}(r))$,
and let $C_y$ bound the implied constants in \eqref{eq:coherent-d}.
For $x\in K_y$, positivity of $D$ gives
$1-p_{\hbar,r}(x)\leq C_y\hbar/r$. If $|\Phi(x)-y| \geq b>0$
and $r\leq b^2/2$, every eigenvalue of $D$ in $[0,r]$ is at least $b^2/2$
away from $g_y(x)$. Thus $p_{\hbar,r}(x)\leq 4C_y\hbar/b^4$ by
\eqref{eq:coherent-d}. Integrating gives, for $\mu=\Phi_*\lambda$,
\begin{equation}\label{eq:window-bounds}
 \left(1-C_y\frac{\hbar}{r}\right)\mu(\{y\})
 \leq \tr(\rho_\hbar^\lambda P_{\hbar,y}(r))
 \leq \mu(\overline B_b(y))+4C_y\frac{\hbar}{b^4}.
\end{equation}

Take $r=r_\hbar$. For each fixed lift the probability tends to
$\mu(\{y\})$, by first letting $\hbar\to0$ and then $b\downarrow0$.
The lower bound is uniform in the lift. Taking infima in this bound
and testing the minimum against every fixed lift proves
\eqref{eq:min-window}, even if no measure minimizes the point mass.
For the maximum, choose maximizing lifts along a subsequence
realizing the limit superior, and pass to a further subsequence on
which the center laws on $Y$ converge to $\mu\in\Pcal$.
The upper bound in \eqref{eq:window-bounds} and the portmanteau inequality
give an upper limit at most $\mu(\overline B_b(y))$ for each $b>0$, hence
at most $\mu(\{y\})$. A fixed lift of a maximizing measure in
Proposition~\ref{prop:tau} gives the opposite bound.

It remains to treat fixed $r>0$. If $y\in S$, lift $\mu_*$ from
Theorem~\ref{thm:classification}. The set $g_y<r/2$ has positive
mass under this lift. On that set
$1-p_{\hbar,r}(x)\leq4C_y\hbar/r^2$, again by \eqref{eq:coherent-d}.
If $y\notin S$, a closed ball about $y$ misses $S$ and the upper bound
in \eqref{eq:window-bounds} tends to zero for a sufficiently small
fixed $r$. The three criteria now follow from
Theorem~\ref{thm:classification}.
\end{proof}

The constraint on the centers is important for the minimum in
\eqref{eq:min-window}. For example, suppose $\Pcal=\{\delta_y\}$
and $y$ is nonisolated in $Y$. Choose $y_j\ne y$ tending to $y$.
Along a sufficiently sparse subsequence $\hbar_j$, coherent states
over $y_j$ have detection probability at most $1/j$ by
\eqref{eq:window-bounds}, with $b=|y_j-y|/2$. At the other parameters
choose centers over $y$. The resulting family is admissible and
its lower limit of detection probabilities is zero.

\subsection{Conditioning on a spectral outcome}
Put $P=P_{\hbar,y}(r_\hbar)$. We use the binary L\"uders instrument
with Kraus operators $P$ and $I-P$. If $\tr(\rho P)>0$, conditioning
on $D_{\hbar,y}\leq r_\hbar$ gives the normalized projected state
$P\rho P/\tr(\rho P)$.

\begin{corollary}\label{cor:projected}
Under the hypotheses of Theorem~\ref{main:spectral}, every admissible
family $(\rho_\hbar)$ satisfies
\[
 \limsup_{\hbar\to0}\tr(\rho_\hbar P)\leq\tau_\zeta(K_y),
\]
and some such family attains this bound as a limit. Whenever
$\tr(\rho_\hbar P)>0$, the $E_\hbar$-law of the normalized projected
state has second moment about $y$ at most $r_\hbar+O_y(\hbar)$.
\end{corollary}
\begin{proof}
For the moment bound use \eqref{eq:spectral-symbol} and
$P D_{\hbar,y}P\leq r_\hbar P$. For the probability bound take a
subsequence realizing the limit superior with input laws converging
to $\mu\in\Pcal$. Along this subsequence the spectral laws of $D_{\hbar,y}$
converge weakly to the law of $|z-y|^2$ for $z$ of law $\mu$.
Indeed, the spectra are uniformly bounded, and \eqref{eq:spectral-symbol}
and (\ref{ax:product}) give convergence of each polynomial moment.
Fix $r>0$. Since $r_\hbar\leq r$ for small $\hbar$, the portmanteau
inequality for the closed set $[0,r]$ bounds the limit superior by
$\mu(\overline B_{\sqrt r}(y))$. Let $r\downarrow0$
and use Proposition~\ref{prop:tau}. Attainment follows from
Theorem~\ref{main:spectral}.
\end{proof}

A spectral projection need not have the form $T_\hbar(F)$ with
$0\leq F\leq1$. We next show that filters of this form attain the
same limiting success, and we determine all the laws that these filters
can produce.

\section{Toeplitz postselection and capacity}\label{sec:postselection}
We assume (\ref{ax:povm})--(\ref{ax:product}). Recall from
\eqref{eq:E} and \eqref{eq:outcome-moment} that $E_\hbar=\Phi_*G_\hbar$
and that the outcome law $\nu_{\rho,\hbar}$ of a density operator $\rho$
satisfies
\[
 \nu_{\rho,\hbar}(B)=\tr(\rho E_\hbar(B)),\qquad
 \nu_{\rho,\hbar}(a)=\tr(\rho T_\hbar(a\circ\Phi))
\]
for Borel sets $B\subset Y$ and bounded Borel functions $a$ on $Y$. By
Definition~\ref{def:admissible}, a family $(\rho_\hbar)$ is admissible if
every weak cluster point of $\nu_{\rho_\hbar,\hbar}$ belongs to $\Pcal$.
By \eqref{eq:tau}, $\tau_\zeta(\Phi^{-1}(C))=\max_{\mu\in\Pcal}\mu(C)$ for
every closed $C\subset Y$. Recall also from
Theorem~\ref{thm:classification} and Section~\ref{sec:quantum} that
$S=\overline{\bigcup_{\mu\in\Pcal}\supp\mu}$ and that
$\rho_\hbar^\lambda=\int_M\Pi_{\hbar,x}\,d\lambda(x)$ for
$\lambda\in\Prob(M)$.

\subsection{The instrument and two estimates}
For $F_\hbar\in C(M,[0,1])$ put $\mathcal K_\hbar=T_\hbar(F_\hbar)$.
Positivity and normalization of the POVM imply
$0\leq\mathcal K_\hbar\leq I$. We use the binary instrument with Kraus
operators $\mathcal K_\hbar$ and $(I-\mathcal K_\hbar^2)^{1/2}$.
Define the \defterm{unnormalized successful outcome law}, or
\defterm{successful law} for short, by
\[
 \sigma_\hbar(B)=\tr(\mathcal K_\hbar\rho_\hbar\mathcal K_\hbar E_\hbar(B)).
\]
Its mass $q_\hbar=\sigma_\hbar(Y)=\tr(\rho_\hbar\mathcal K_\hbar^2)$ is the
\defterm{success probability}. When $q_\hbar>0$, the \defterm{posterior state} is
$\mathcal K_\hbar\rho_\hbar\mathcal K_\hbar/q_\hbar$, and its outcome law is the
\defterm{posterior law} $\eta_\hbar=\sigma_\hbar/q_\hbar$.
A \defterm{(Toeplitz) filtering protocol} is a pair of families
$(\rho_\hbar,F_\hbar)$ using this instrument followed on success by
the measurement $E_\hbar$. Its \defterm{input laws} are the outcome laws
$\nu_{\rho_\hbar,\hbar}$. It is \defterm{admissible} if its input
family $(\rho_\hbar)$ is admissible, and it has \defterm{eventually
positive success} if $q_\hbar>0$ for all sufficiently small $\hbar$.
Even then, the family of posterior states need not be admissible.

Consider first a fixed filter. Here and below, smooth functions on $Y$
are restrictions of smooth functions on $\R^d$. Let $0\leq f\leq1$ be
smooth on $Y$ and put $F=f\circ\Phi$. Two applications of the product
estimate show that
\[
 T_\hbar(F)T_\hbar(a\circ\Phi)T_\hbar(F)
 =T_\hbar((f^2a)\circ\Phi)+O_{f,a}(\hbar)
\]
for smooth $a$. Taking the trace against the input state, we obtain
\begin{equation}\label{eq:filterlimit}
 \sigma_\hbar(a)=\nu_{\rho_\hbar,\hbar}(f^2a)+O_{f,a}(\hbar).
\end{equation}
Since all input and successful laws have mass at most one, smooth
approximation extends the resulting convergence to continuous test
functions. Here and below, $g\mu$ denotes the measure
$B\mapsto\int_B g\,d\mu$ for bounded nonnegative Borel $g$. Thus, if the
input laws converge to $\mu$, the successful laws converge to $f^2\mu$,
and if $\mu(f^2)>0$, the posterior laws converge to $f^2\mu/\mu(f^2)$.

For fixed $f$ this computation describes the surviving mass. For
a filter depending on $\hbar$ we need an error bound independent
of its derivatives.

The bound involves the \defterm{noise operator}
\[
 \mathcal N_\hbar(u)=T_\hbar(u^2)-T_\hbar(u)^2,\qquad u\in C(M),
\]
which appears in the noise inequality for POVMs \cite{Pol12}.

\begin{lemma}\label{lem:domination}
For a smooth real $b$ on $Y$ and any continuous $[0,1]$-valued
filter with success probability $q_\hbar$, the successful law satisfies
\begin{equation}\label{eq:postselection-domination}
 \sqrt{\sigma_\hbar(b^2)}
 \leq\sqrt{\nu_{\rho_\hbar,\hbar}(b^2)}
     +\min\{\tfrac12,q_\hbar^{1/4}\}
       \norm{\mathcal N_\hbar(b\circ\Phi)}^{1/2}.
\end{equation}
The last term is $O_b(\sqrt\hbar\,q_\hbar^{1/4})$, uniformly in the
input and filter.
\end{lemma}
\begin{proof}
Fix $\hbar$ and suppress it from the
notation. The complex extension of the POVM integral $T$ is positive
on the commutative algebra $C(M,\mathbb C)$. It is therefore completely
positive and has a representation $T(u)=V^*\pi(u)V$ with $\pi$ a unital
$*$-representation \cite[Theorems~1 and~4]{Stinespring}. Since $T(1)=I$,
$V$ is an isometry. Fix a smooth real function $b$ on $Y$, and for an
arbitrary filter $F\in C(M,[0,1])$ and input state $\rho$ put
\[
 Q=VV^*,\qquad X=\pi(b\circ\Phi),\qquad W=V\rho^{1/2}.
\]
Then $QW=W$, and the Kraus operator $\mathcal K=T(F)$ satisfies
$V\mathcal K=Q\pi(F)V$. By \eqref{eq:outcome-moment} and the definition of
the successful law, the Hilbert--Schmidt norms of $W$, $XW$, and
$XQ\pi(F)W$ are $1$, $\nu_\rho(b^2)^{1/2}$, and $\sigma(b^2)^{1/2}$.

Since $X$ is self-adjoint, the off-diagonal blocks of $[X,Q]$ are
$(I-Q)XQ$ and its negative adjoint. As $V$ is an isometry onto the
range of $Q$,
\[
 \norm{[X,Q]}^2=\norm{(I-Q)XV}^2=\norm{V^*X(I-Q)XV}
 =\norm{\mathcal N(b\circ\Phi)}.
\]
The operator $2\pi(F)-I$ is a self-adjoint contraction commuting with
$X$, and since $QW=W$,
\[
 2XQ\pi(F)W=\bigl(I+Q(2\pi(F)-I)\bigr)XW+[X,Q](2\pi(F)-I)W.
\]
The first operator on the right has norm at most $2$, giving the
bound with coefficient $1/2$ by the Hilbert--Schmidt triangle
inequality. For the other coefficient use
\begin{gather*}
 XQ\pi(F)W=Q\pi(F)XW+[X,Q]\pi(F)W,\\
 \norm{\pi(F)W}_{\mathrm{HS}}^2
 \leq\tr(\rho\mathcal K)\leq\sqrt{\tr(\rho\mathcal K^2)}=\sqrt q.
\end{gather*}
Here $\pi(F)^2\leq\pi(F)$, and the second inequality is
Cauchy--Schwarz in the state $\rho$. Since $\norm{Q\pi(F)}\leq1$, the
same argument proves
\eqref{eq:postselection-domination}. The rate follows from
(\ref{ax:product}).
\end{proof}

\subsection{A prescribed probability of success}
Write $\nu_\hbar=\nu_{\rho_\hbar,\hbar}$ for the input laws of a family
$(\rho_\hbar)$, and let $0<q_\hbar\leq1$ and $\eta\in\Prob(Y)$. Recall
that \eqref{eq:local-order} is the condition
\[
 \liminf_{\hbar\to0}\frac{\nu_\hbar(U)}{q_\hbar}\geq\eta(U)
 \qquad\text{for every open }U\subset Y.
\]
We call it the \defterm{open-set condition}.

\begin{proof}[Proof of Theorem~\ref{main:classification}, part~\ref{part:fixed}]
For necessity assume only $\hbar^2=o(q_\hbar)$, where $q_\hbar$
is the prescribed probability. If $U$ is open in $Y$,
choose a smooth $0\leq b\leq1$ supported in $U$. Dividing
\eqref{eq:postselection-domination} by $\sqrt{q_\hbar}$ gives
\[
 \sqrt{\eta_\hbar(b^2)}\leq
 \sqrt{\nu_\hbar(U)/q_\hbar}+O_b\bigl((\hbar^2/q_\hbar)^{1/4}\bigr).
\]
For every compact subset of $U$ we can choose $b$ equal to one on
that subset. Inner regularity of $\eta$ gives the open-set condition.

Conversely, assume \eqref{eq:local-order} and $\hbar=o(q_\hbar)$.
We first obtain the desired probability up to a relative error tending
to zero. Fix $0<\varepsilon<1/2$. By taking compact subsets of a finite
Borel partition of mesh less than $\varepsilon$, choose pairwise disjoint compact sets $C_i$ of
diameter less than $\varepsilon$ such that
\[
 w_i=\eta(C_i)>0,\qquad \sum_i w_i>1-\varepsilon.
\]
Choose pairwise disjoint open neighborhoods $V_i$ of $C_i$ in
$\R^d$ of diameter less than $2\varepsilon$ and smooth $[0,1]$-valued functions
$b_i$ supported in $V_i$, each equal to one on a neighborhood of $C_i$.
Applying \eqref{eq:local-order} to
$\operatorname{int}_Y\{y\in Y\mid b_i(y)=1\}\supset C_i$ gives
$\nu_\hbar(b_i^2)\geq(1-\varepsilon)q_\hbar w_i$ for all sufficiently small
$\hbar$. Put
\[
 f^0_\hbar=\sum_i
 \left(\frac{(1-\varepsilon)q_\hbar w_i}{\nu_\hbar(b_i^2)}\right)^{1/2} b_i.
\]
The coefficients belong to $[0,1]$, so the disjoint supports give
$0\leq f^0_\hbar\leq1$. For the successful law $\sigma_\hbar^0$
obtained from $f^0_\hbar\circ\Phi$, the calculation of
\eqref{eq:filterlimit} yields
\[
 \frac{\sigma_\hbar^0(a)}{q_\hbar}
  =(1-\varepsilon)\sum_i w_i\frac{\nu_\hbar(b_i^2a)}{\nu_\hbar(b_i^2)}
       +O_{\varepsilon,a}(\hbar/q_\hbar)
\]
for fixed smooth $a$. Indeed, expanding the product into pairs of
$b_i$ uses only finitely many fixed symbols for each $\varepsilon$, and
$b_i b_j=0$ for $i\ne j$. The main term differs from $\eta(a)$ by
at most $2\varepsilon\norm a_\infty+\omega_a(2\varepsilon)$, where $\omega_a$ is the
modulus of continuity on $Y$.

Let $\varepsilon$ decrease to zero along a sequence. At step $m$ choose a
threshold for $\hbar$ below which all coefficients are defined and
the remainders for $1$ and the first $m$ members of a countable
dense family of smooth tests in $C(Y)$ are less than $\varepsilon/2$ in absolute
value. Take the thresholds strictly decreasing to zero and use step
$m$ between successive thresholds. Since the main term for $1$ is
at most $1-\varepsilon$, this gives
\[
 q_\hbar^0=\sigma_\hbar^0(1)\leq q_\hbar,\qquad
 q_\hbar^0/q_\hbar\to1,\qquad
 \sigma_\hbar^0/q_\hbar\rightharpoonup\eta.
\]

Finally, interpolate from $\mathcal K_0=T_\hbar(f^0_\hbar\circ\Phi)$ to $I$
by $\mathcal K_t=(1-t)\mathcal K_0+tI$. By continuity choose $t\in[0,1]$ so that
$\tr(\rho_\hbar \mathcal K_t^2)=q_\hbar$. Here
$\mathcal K_t=T_\hbar(((1-t)f^0_\hbar+t)\circ\Phi)$, and the function
$(1-t)f^0_\hbar+t$ is again smooth with values in $[0,1]$.
Since $0\leq \mathcal K_0\leq \mathcal K_t$ and they commute,
\[
 \norm{(\mathcal K_t-\mathcal K_0)\rho_\hbar^{1/2}}_{\mathrm{HS}}^2
 \leq\tr(\rho_\hbar(\mathcal K_t^2-\mathcal K_0^2))=q_\hbar-q_\hbar^0.
\]
Let $\sigma_\hbar$ be the successful law for $\mathcal K_t$.
For $\norm a_\infty\leq1$ we have $\norm{T_\hbar(a\circ\Phi)}\leq1$.
Expanding the difference and applying Cauchy--Schwarz gives
\begin{align*}
 |\sigma_\hbar(a)-\sigma_\hbar^0(a)|
 &\leq(\sqrt{q_\hbar}+\sqrt{q_\hbar^0})\,
       \norm{(\mathcal K_t-\mathcal K_0)\rho_\hbar^{1/2}}_{\mathrm{HS}}\\
 &\leq 2\sqrt{q_\hbar}\sqrt{q_\hbar-q_\hbar^0}=o(q_\hbar).
\end{align*}
Thus the exact adjustment preserves the posterior limit.
\end{proof}

No rate restriction is needed if one selects a part of the input law
directly, without an instrument. For any $0<q_\hbar\leq1$, condition
\eqref{eq:local-order} is equivalent to the existence of measures
$\lambda_\hbar\leq\nu_\hbar$ of mass $q_\hbar$ with
$\lambda_\hbar/q_\hbar\rightharpoonup\eta$. Necessity follows from the
open-set portmanteau inequality. For sufficiency take $\varepsilon$, $w_i$
and $V_i$ as above, replacing each $V_i$ by $V_i\cap Y$.
For all sufficiently small $\hbar$ put
\[
 \lambda^0_\hbar=\sum_i\frac{(1-\varepsilon)q_\hbar w_i}{\nu_\hbar(V_i)}\,
 \mathbf1_{V_i}\nu_\hbar,\qquad
 \lambda_\hbar=\lambda^0_\hbar
 +\frac{q_\hbar-\lambda^0_\hbar(Y)}{1-\lambda^0_\hbar(Y)}
 (\nu_\hbar-\lambda^0_\hbar).
\]
Then $\lambda^0_\hbar\leq\lambda_\hbar\leq\nu_\hbar$,
$\lambda_\hbar(Y)=q_\hbar$, and
$q_\hbar-\lambda^0_\hbar(Y)\leq2\varepsilon q_\hbar$. Letting $\varepsilon$ decrease along a
diagonal sequence gives the desired limit.

For Toeplitz filters, the successful law need not be dominated by the
input law at finite $\hbar$. For example, take $\Phi=z$ on one sphere,
the north pole state at $k=1$ and the filter $(1+x)/2$ in the spin
measurement of Section~\ref{subsec:spin-povm}. Let $v_1$ and $v_0$ be the
north and south pole vectors. At $k=1$ the coherent projector at $n$
is $I/2+n\cdot\mathbf S$. Since the spherical average of $x^2$ is
$1/3$ and those of $x,xy,xz$ vanish, $\int x\,dG_1=2\mathbf S_1/3$.
Thus the Kraus operator is $\mathcal K=I/2+\mathbf S_1/3$, and
$\mathcal Kv_1=\frac12v_1+\frac16v_0$ with a suitable choice of phases.
At the south pole the successful density is positive and the input
density vanishes. By continuity the successful mass exceeds the input
mass on a sufficiently small southern cap, which is a preimage under $z$.

\begin{corollary}[One preparation for all pseudoheavy fibers]\label{cor:prescribed}
Let $\lambda$ be any fixed lift of $\mu_*$ in
Theorem~\ref{thm:classification}. Fix $0<q_\hbar\leq1$ with
$q_\hbar\to0$ and $\hbar=o(q_\hbar)$. From the single input family
$\rho_\hbar^\lambda$ one can obtain $\eta_\hbar\rightharpoonup\eta$
with these success probabilities if and only if $\supp\eta\subset S$.
In particular, one can obtain posterior limit $\delta_y$ if and only if $K_y$ is
pseudoheavy.
\end{corollary}
\begin{proof}
If $\supp\eta\subset S$, every open $U$ of positive $\eta$-measure
has $\mu_*(U)>0$. The input laws converge to $\mu_*$, so the
left-hand side of \eqref{eq:local-order} is infinite for those $U$.
If $\supp\eta$ meets $Y\setminus S$, take an open $U$ of positive
$\eta$-measure whose closure misses $S$. A smooth nonnegative
cutoff equal to one on $\overline U$ and zero on $S$ gives
$\nu_\hbar(U)=O(\hbar)$ by \eqref{eq:center-comparison} and
(\ref{ax:berezin}). Thus the open-set condition fails.
\end{proof}

In Example~\ref{ex:countable} the same preparation therefore works
for every $L_d$, even though all of these fibers have capacity zero.
Fixing a lift controls how much mass can leak away
from $S$ at finite $\hbar$.

\begin{remark}\label{rem:success-scale}
At $q_\hbar=\hbar$ the open-set condition remains necessary, but it need
not suffice under (\ref{ax:povm})--(\ref{ax:product}) alone. Take a
nonconstant $\Phi$ and points $x_0,x_1$ with distinct values $y_0,y_1$. Let
$G_\hbar$ and $\Pi_{\hbar,x}$ satisfy these assumptions, and for small $\hbar$
add a one-dimensional summand by
\[
 G'_\hbar=G_\hbar\oplus\bigl((1-\hbar)\delta_{x_0}+\hbar\delta_{x_1}\bigr),
 \qquad \Pi'_{\hbar,x}=\Pi_{\hbar,x}\oplus0.
\]
Normalization and the Berezin transform are unchanged, while on the
new summand the product error is bounded by
$4\hbar\norm F_\infty\norm G_\infty$. An input supported on this
summand satisfies the open-set condition \eqref{eq:local-order} for
$q_\hbar=\hbar$ and $\eta=\delta_{y_1}$. Every filter acts on the
summand by a scalar,
so after any successful filtering the law still tends to
$\delta_{y_0}$. This construction uses the freedom in
(\ref{ax:povm}) to choose the projectors separately from the POVM.
\end{remark}

\subsection{Limiting laws and optimal success}
\begin{proof}[Proof of Theorem~\ref{main:classification}, part~\ref{part:limiting}]
For necessity, if the input laws tend to $\mu$ and the successful
laws to $\sigma$, Lemma~\ref{lem:domination} gives
$\sigma(b^2)\leq\mu(b^2)$ for every smooth real $b$. For continuous
$a\geq0$, approximating
$\sqrt a$ uniformly by smooth real functions $b_n$ gives
$\sigma(a)\leq\mu(a)$. Since nonnegative continuous functions determine
the order of finite measures, $\sigma\leq\mu$. Moreover, $\mu\in\Pcal$
by admissibility. If in addition $q_\hbar\to q$ and
$\eta_\hbar\rightharpoonup\eta$, then
$\sigma_\hbar=q_\hbar\eta_\hbar\rightharpoonup q\eta$, and hence
$q\eta\leq\mu$.

For sufficiency when $q>0$, fix any preparation with input limit
$\mu$. Such preparations exist by Proposition~\ref{thm:quantum}.
For every open $U$,
$\liminf_{\hbar\to0}\nu_\hbar(U)\geq\mu(U)\geq q\eta(U)$.
Apply part~\ref{part:fixed} with $q_\hbar=q$.
When $q=0$, choose $\lambda,\lambda'\in\Prob(M)$ with
$\Phi_*\lambda=\mu$ and $\Phi_*\lambda'=\eta$, and for small $\hbar$ put
\[
 q_\hbar=\sqrt\hbar,\qquad
 \rho_\hbar=(1-q_\hbar)\rho_\hbar^\lambda+q_\hbar\rho_\hbar^{\lambda'}.
\]
By \eqref{eq:center-comparison} the input law tends to $\mu$, and hence
the family is admissible, even if $\eta\notin\Pcal$. For open $U$ we have
$\nu_\hbar(U)/q_\hbar\geq\nu_{\rho_\hbar^{\lambda'},\hbar}(U)$, whose
limit inferior is at least $\eta(U)$. Apply part~\ref{part:fixed}
again.

It remains to maximize the limiting success probability for a fixed
posterior law $\delta_y$, $y\in Y$. Consider an admissible protocol with
$q_\hbar\to q$ and $\eta_\hbar\rightharpoonup\delta_y$. Its input laws
need not converge, but along a subsequence they converge to some
$\mu\in\Pcal$, and the necessity part, applied along this subsequence,
gives $q\delta_y\leq\mu$. For a given $\mu\in\Pcal$, this order
condition is equivalent to $q\leq\mu(\{y\})$. By
Proposition~\ref{prop:tau}, the largest possible limit is therefore
$\max_{\mu\in\Pcal}\mu(\{y\})=\tau_\zeta(K_y)$. The construction above
attains this limit even when the capacity is zero. The capacity equals
one exactly when $\delta_y\in\Pcal$, that is, when $K_y$ is heavy
(Theorem~\ref{thm:classification}).
\end{proof}

\begin{corollary}[Concentration on a closed set]\label{cor:concentration-yield}
Let $C\subset Y$ be nonempty and closed, and consider admissible
filtering protocols with eventually positive success. If every weak
cluster point of the posterior laws is supported in $C$, then
\[
 \limsup_{\hbar\to0}q_\hbar\leq\tau_\zeta(\Phi^{-1}(C)).
\]
Some protocol whose posterior laws converge to a law supported in $C$
has $q_\hbar\to\tau_\zeta(\Phi^{-1}(C))$, even when this capacity is
zero. In particular, an admissible protocol can have
$q_\hbar\to1$ and all posterior cluster points supported in $C$
if and only if $\Phi^{-1}(C)$ is heavy.
\end{corollary}
\begin{proof}
Pass to a subsequence along which $q_\hbar$ tends to its limit superior
$q$, the input laws converge to some $\mu$, and the posterior laws
converge to some $\eta\in\Prob(C)$. Then $\mu\in\Pcal$ by
admissibility. The necessity part of
Theorem~\ref{main:classification}, applied along this subsequence, gives
$q\eta\leq\mu$, and hence $q\leq\mu(C)\leq\tau_\zeta(\Phi^{-1}(C))$ by
\eqref{eq:tau}. Conversely, let $\mu\in\Pcal$ maximize $\mu(C)$. If
$\mu(C)>0$, the choice $q=\mu(C)$ and $\eta=\mu|_C/\mu(C)$ satisfies
$q\eta\leq\mu$, and if $\mu(C)=0$, so do $q=0$ and every
$\eta\in\Prob(C)$. These choices are realized by
Theorem~\ref{main:classification}, and $\mu(C)=\tau_\zeta(\Phi^{-1}(C))$
by \eqref{eq:tau}. The last claim follows from
Proposition~\ref{prop:tau}.
\end{proof}

The condition $q\eta\leq\mu$ depends on the allowed instrument. A general
instrument could discard the input and prepare any desired state.

\subsection{Small success probabilities for the product spin measurement}
The obstruction in Remark~\ref{rem:success-scale} disappears for
the product of the two spin-$k/2$ coherent POVMs on $S^2\times S^2$.
For this measurement, symbols with separated supports have
exponentially small products. This gives a sharper result for a fixed
map.

\begin{proposition}\label{prop:spin-success}
Let $\Phi$ be a fixed smooth involutive map on $S^2\times S^2$.
For the product POVM $G_k\otimes G_k$ of
Section~\ref{subsec:spin-povm}, with $\hbar=1/k$, the equivalence in
part~\ref{part:fixed} of Theorem~\ref{main:classification} holds
for every sequence $0<q_{1/k}\leq1$ with $\log(1/q_{1/k})=o(k)$.
The filters in the sufficiency statement may still be chosen as
smooth functions of $\Phi$.
\end{proposition}
\begin{proof}
We first show that symbols with separated supports have exponentially
small products. If bounded Borel symbols $u,v$ have supports in fixed
disjoint closed
sets, then for any bounded Borel symbol $F$,
\begin{equation}\label{eq:spin-separated}
 \norm{T_k(u)T_k(F)T_k(v)}
 \leq C e^{-\kappa k}\norm u_\infty\norm F_\infty\norm v_\infty
\end{equation}
for some $C,\kappa>0$ depending only on the two sets.
Indeed, let $dx$ be the product of the normalized area measures and
$\Pi_x$ the projector onto the product coherent vector $|x\rangle$ at
$x\in S^2\times S^2$. Then
\begin{gather*}
 T_k(u)T_k(F)T_k(v)=(k+1)^6\iiint u(x)F(y)v(z)\,
 \Pi_x\Pi_y\Pi_z\,dx\,dy\,dz,\\
 \norm{\Pi_x\Pi_y\Pi_z}=|\langle x\mid y\rangle|\,|\langle y\mid z\rangle|.
\end{gather*}
At least one of the distances from $x$ to $y$ and from $y$ to $z$ is at least
half the distance between the two sets. By \eqref{eq:spin-overlap},
at least one sphere factor then contributes at most $\theta^k$ with
$0<\theta<1$.
The normalization factor $(k+1)^6$ can be absorbed by reducing
the exponent. Taking $F=1$ gives the two-factor estimate.

Put $q=q_{1/k}$ and suppress composition with $\Phi$ for symbols
on $Y$. For necessity choose smooth $0\leq b,\chi\leq1$ supported in an
open $U\subset Y$, with $\chi=1$ near $\supp b$. Let $A=T_k(b^2)$
and $\mathcal K=T_k(F_k)$ for any filter $F_k\in C(S^2\times S^2,[0,1])$.
The preimages of the supports of $b$ and $1-\chi$ are separated since $\Phi$
is fixed.
By \eqref{eq:spin-separated}, with $B=\mathcal K(I-T_k(\chi))$,
\[
 \norm{A^{1/2}B}^2\leq\norm B\,\norm{AB}=O(e^{-\kappa k}).
\]
Split $\mathcal K=\mathcal KT_k(\chi)+B$ and use
$T_k(\chi)^2\leq T_k(\chi)\leq E_{1/k}(U)$.
Since $\norm{A^{1/2}\mathcal K}\leq1$, the triangle inequality for
$\norm{A^{1/2}\mathcal K\rho_{1/k}^{1/2}}_{\mathrm{HS}}$ gives
\[
 \sqrt{\sigma_{1/k}(b^2)}
 \leq\sqrt{\nu_{1/k}(U)}+O(e^{-\kappa k/2}).
\]
The error is $o(\sqrt q)$. Choosing $b=1$ on any given compact
subset of $U$ proves the open-set condition as before.

For sufficiency use the construction in the proof of
part~\ref{part:fixed} of Theorem~\ref{main:classification}.
For fixed $0<\varepsilon<1/2$, the compact sets $C_i$ have diameter
less than $\varepsilon$ and weights
$w_i=\eta(C_i)>0$ with $\sum_iw_i>1-\varepsilon$. The cutoffs $b_i$
equal one near $C_i$ and have support in pairwise disjoint open
sets $V_i$ of diameter less than $2\varepsilon$.
Set $B_i=T_k(b_i)$ and $m_i=\tr(\rho_{1/k}B_i^2)$. Choose
$0\leq a_i\leq1$ equal to one near $C_i$, with support in the
interior of $\{b_i=1\}$. By the two-factor estimate applied to
$1-b_i$ and $a_i$,
\[
 B_iT_k(a_i)B_i=T_k(a_i)+O(e^{-\kappa k}).
\]
Here and below $\kappa>0$ may decrease for this fixed finite
family. Since $B_iT_k(a_i)B_i\leq B_i^2$, condition
\eqref{eq:local-order}, applied to a neighborhood of $C_i$ on which
$a_i=1$, gives
$m_i\geq(1-\varepsilon/2)qw_i-O(e^{-\kappa k})\geq(1-\varepsilon)qw_i$
for large $k$. Use the preliminary symbol
\[
 f^0_{1/k}=\sum_i\left(\frac{(1-\varepsilon)qw_i}{m_i}\right)^{1/2}b_i.
\]
The coefficients are at most one. For a fixed continuous test $a$
the cross terms $B_iT_k(a)B_j$, $i\ne j$, are exponentially small
by \eqref{eq:spin-separated}. For each $i$ the functional
$a\mapsto\tr(\rho_{1/k}B_iT_k(a)B_i)$ is integration against a positive
measure of mass $m_i$, which puts exponentially small mass outside $V_i$
by the two-factor estimate for $b_i$ and
$\mathbf1_{Y\setminus V_i}$. Thus for $y_i\in C_i$,
\[
 \left|\frac{\sigma_{1/k}^0(a)}q-(1-\varepsilon)\sum_i w_i a(y_i)\right|
 \leq\omega_a(2\varepsilon)+O_{\varepsilon,a}(e^{-\kappa k}/q).
\]
The remainder tends to zero for each fixed $\varepsilon$, and
$(1-\varepsilon)\sum_i w_i a(y_i)$ differs from $\eta(a)$ by at most
$2\varepsilon\norm a_\infty+\omega_a(\varepsilon)$. For $a=1$ we have
$(1-\varepsilon)^2<(1-\varepsilon)\sum_i w_i\leq1-\varepsilon$.
The same diagonal choice and interpolation as in the proof of
part~\ref{part:fixed} therefore give exact success and the required
posterior limit.
\end{proof}

The capacity $\tau_\zeta(K_y)$ is thus both the limit of the maximal
detection probability (Theorem~\ref{main:spectral}) and the largest
limiting success probability of a filter
(Theorem~\ref{main:classification}). The common preparation of
Corollary~\ref{cor:prescribed} also detects the pseudoheavy fibers
where this capacity vanishes.

\section*{Statements and Declarations}

\noindent\textbf{Funding.}
This work was supported by the Japan Society for the Promotion of Science
through JSPS KAKENHI Grant Number JP26K16979.

\medskip
\noindent\textbf{Competing interests.}
The author declares that there are no competing interests.

\medskip
\noindent\textbf{Data availability.}
No datasets were generated or analyzed for this article.

\medskip
\noindent\textbf{Use of AI.}
The author used generative AI tools (ChatGPT, Claude, and Gemini via
Antigravity) to explore possible results and proof strategies and to
check calculations numerically. These tools also helped the author
search the literature, check references, and draft and revise the
manuscript in \LaTeX. The author has verified all proofs in this paper
and takes full responsibility for its contents.

\begingroup
\raggedright
\bibliographystyle{amsplain}
\bibliography{quantum}

@article{BFZ,
  author = {Benavoli, A. and Facchini, A. and Zaffalon, M.},
  title = {Quantum mechanics: The {Bayesian} theory generalized to the space of {Hermitian} matrices},
  journal = {Phys. Rev. A},
  volume = {94},
  year = {2016},
  pages = {042106},
  doi = {10.1103/PhysRevA.94.042106},
  url = {https://doi.org/10.1103/PhysRevA.94.042106},
  note = {\url{https://doi.org/10.1103/PhysRevA.94.042106}},
}

@article{CP,
  author = {Charles, L. and Polterovich, L.},
  title = {Quantum speed limit versus classical displacement energy},
  journal = {Ann. Henri Poincar\'e},
  volume = {19},
  year = {2018},
  number = {4},
  pages = {1215--1257},
  doi = {10.1007/s00023-018-0649-7},
  url = {https://doi.org/10.1007/s00023-018-0649-7},
  note = {\url{https://doi.org/10.1007/s00023-018-0649-7}},
}

@article{DGPZ,
  author = {Dickstein, A. and Ganor, Y. and Polterovich, L. and Zapolsky, F.},
  title = {Symplectic topology and ideal-valued measures},
  journal = {Selecta Math. (N.S.)},
  volume = {30},
  number = {5},
  year = {2024},
  pages = {Article 88},
  doi = {10.1007/s00029-024-00967-x},
  url = {https://doi.org/10.1007/s00029-024-00967-x},
  note = {\url{https://doi.org/10.1007/s00029-024-00967-x}},
}

@misc{Dickstein,
  author = {Dickstein, A.},
  title = {Quantitative thick-fiber property},
  year = {2026},
  eprint = {2611.31071v1},
  archivePrefix = {arXiv},
  primaryClass = {math.SG},
  url = {https://arxiv.org/abs/2611.31071v1},
  note = {\href{https://arxiv.org/abs/2611.31071v1}{arXiv:2611.31071v1}},
}

@article{DZ,
  author = {Dickstein, A. and Zapolsky, F.},
  title = {Constraints on symplectic quasi-states},
  journal = {Int. J. Math.},
  volume = {37},
  year = {2026},
  number = {7},
  pages = {2650029},
  doi = {10.1142/S0129167X26500291},
  url = {https://doi.org/10.1142/S0129167X26500291},
  note = {\url{https://doi.org/10.1142/S0129167X26500291}; \href{https://arxiv.org/abs/2407.08014v2}{arXiv:2407.08014v2}},
}

@article{EP,
  author = {Entov, M. and Polterovich, L.},
  title = {Quasi-states and symplectic intersections},
  journal = {Comment. Math. Helv.},
  volume = {81},
  year = {2006},
  number = {1},
  pages = {75--99},
  doi = {10.4171/CMH/43},
  url = {https://doi.org/10.4171/CMH/43},
  note = {\url{https://doi.org/10.4171/CMH/43}},
}

@article{EPZ,
  author = {Entov, M. and Polterovich, L. and Zapolsky, F.},
  title = {An ``anti-{Gleason}'' phenomenon and simultaneous measurements in classical mechanics},
  journal = {Found. Phys.},
  volume = {37},
  year = {2007},
  number = {8},
  pages = {1306--1316},
  doi = {10.1007/s10701-007-9158-0},
  url = {https://doi.org/10.1007/s10701-007-9158-0},
  note = {\url{https://doi.org/10.1007/s10701-007-9158-0}},
}

@article{HS,
  author = {Hohloch, S. and Santos, P.},
  title = {{(Non)displaceability} in semitoric systems},
  journal = {J. Fixed Point Theory Appl.},
  volume = {28},
  year = {2026},
  number = {4},
  pages = {Article 88},
  doi = {10.1007/s11784-026-01346-z},
  eprint = {2411.16601v3},
  archivePrefix = {arXiv},
  primaryClass = {math.SG},
  url = {https://doi.org/10.1007/s11784-026-01346-z},
  note = {\url{https://doi.org/10.1007/s11784-026-01346-z}; \href{https://arxiv.org/abs/2411.16601v3}{arXiv:2411.16601v3}},
}

@article{KO,
  author = {Kawasaki, M. and Orita, R.},
  title = {Existence of pseudoheavy fibers of moment maps},
  journal = {Commun. Contemp. Math.},
  volume = {23},
  year = {2021},
  number = {5},
  pages = {2050047},
  doi = {10.1142/S0219199720500479},
  url = {https://doi.org/10.1142/S0219199720500479},
  note = {\url{https://doi.org/10.1142/S0219199720500479}; \href{https://arxiv.org/abs/1901.09395}{arXiv:1901.09395}},
}

@article{LF,
  author = {Le Floch, Y.},
  title = {Bounds for fidelity of semiclassical {Lagrangian} states in {K\"ahler} quantization},
  journal = {J. Math. Phys.},
  volume = {59},
  year = {2018},
  number = {8},
  pages = {082103},
  doi = {10.1063/1.5030410},
  url = {https://doi.org/10.1063/1.5030410},
  note = {\url{https://doi.org/10.1063/1.5030410}},
}

@article{MSV,
  author = {Mak, C. Y. and Sun, Y. and Varolg\"une\c{s}, U.},
  title = {A characterization of heaviness in terms of relative symplectic cohomology},
  journal = {J. Topol.},
  volume = {17},
  year = {2024},
  number = {1},
  pages = {e12327},
  doi = {10.1112/topo.12327},
  url = {https://doi.org/10.1112/topo.12327},
  note = {\url{https://doi.org/10.1112/topo.12327}; \href{https://arxiv.org/abs/2301.12625}{arXiv:2301.12625}},
}

@article{Pol12,
  author = {Polterovich, L.},
  title = {Quantum unsharpness and symplectic rigidity},
  journal = {Lett. Math. Phys.},
  volume = {102},
  year = {2012},
  number = {3},
  pages = {245--264},
  doi = {10.1007/s11005-012-0564-7},
  url = {https://doi.org/10.1007/s11005-012-0564-7},
  note = {\url{https://doi.org/10.1007/s11005-012-0564-7}},
}

@article{Pol14,
  author = {Polterovich, L.},
  title = {Symplectic geometry of quantum noise},
  journal = {Comm. Math. Phys.},
  volume = {327},
  year = {2014},
  number = {2},
  pages = {481--519},
  doi = {10.1007/s00220-014-1937-9},
  url = {https://doi.org/10.1007/s00220-014-1937-9},
  note = {\url{https://doi.org/10.1007/s00220-014-1937-9}},
}

@book{PR,
  author = {Polterovich, L. and Rosen, D.},
  title = {Function Theory on Symplectic Manifolds},
  series = {CRM Monograph Series},
  volume = {34},
  publisher = {American Mathematical Society},
  address = {Providence, RI},
  year = {2014},
  doi = {10.1090/crmm/034},
  url = {https://doi.org/10.1090/crmm/034},
  note = {\url{https://doi.org/10.1090/crmm/034}},
}

@article{Stinespring,
  author = {Stinespring, W. F.},
  title = {Positive functions on {C}*-algebras},
  journal = {Proc. Amer. Math. Soc.},
  volume = {6},
  year = {1955},
  number = {2},
  pages = {211--216},
  doi = {10.1090/S0002-9939-1955-0069403-4},
  url = {https://doi.org/10.1090/S0002-9939-1955-0069403-4},
  note = {\url{https://doi.org/10.1090/S0002-9939-1955-0069403-4}},
}

@article{EP09,
 author={Entov, M. and Polterovich, L.},
 title={Rigid subsets of symplectic manifolds},
 journal={Compos. Math.}, volume={145}, number={3},
 pages={773--826}, year={2009}, doi={10.1112/S0010437X0900400X},
 eprint={0704.0105}, archivePrefix={arXiv},
 note={\url{https://doi.org/10.1112/S0010437X0900400X}}
}

@misc{Peng10,
 author={Peng, S.},
 title={Nonlinear Expectations and Stochastic Calculus under Uncertainty},
 year={2010}, eprint={1002.4546}, archivePrefix={arXiv},
 note={\url{https://arxiv.org/abs/1002.4546}}
}

@article{FOOO19,
  author = {Fukaya, K. and Oh, Y.-G. and Ohta, H. and Ono, K.},
  title = {Spectral invariants with bulk, quasi-morphisms and {L}agrangian {F}loer theory},
  journal = {Mem. Amer. Math. Soc.},
  volume = {260},
  year = {2019},
  number = {1254},
  pages = {x+266 pp.},
  doi = {10.1090/memo/1254},
  url = {https://doi.org/10.1090/memo/1254},
  note = {\url{https://doi.org/10.1090/memo/1254}; \href{https://arxiv.org/abs/1105.5123}{arXiv:1105.5123}},
}

@incollection{PVN,
  author = {Pelayo, {\'A}. and V{\~u} Ng{\d{o}}c, S.},
  title = {Spectral limits of semiclassical commuting self-adjoint operators},
  booktitle = {A Mathematical Tribute to Professor Jos{\'e} Mar{\'i}a Montesinos Amilibia},
  publisher = {Universidad Complutense de Madrid},
  address = {Madrid},
  year = {2016},
  pages = {527--546},
  note = {\href{https://arxiv.org/abs/1506.04591v1}{arXiv:1506.04591v1}},
}

@article{CLV,
  author = {Cerjan, A. and Loring, T. A. and Vides, F.},
  title = {Quadratic pseudospectrum for identifying localized states},
  journal = {J. Math. Phys.},
  volume = {64},
  year = {2023},
  number = {2},
  pages = {023501},
  doi = {10.1063/5.0098336},
  url = {https://doi.org/10.1063/5.0098336},
  note = {\url{https://doi.org/10.1063/5.0098336}},
}

@article{ZZreg,
  author = {Zelditch, S. and Zhou, P.},
  title = {Central limit theorem for spectral partial {Bergman} kernels},
  journal = {Geom. Topol.},
  volume = {23},
  year = {2019},
  number = {4},
  pages = {1961--2004},
  doi = {10.2140/gt.2019.23.1961},
  url = {https://doi.org/10.2140/gt.2019.23.1961},
  note = {\url{https://doi.org/10.2140/gt.2019.23.1961}},
}

@article{ZZcrit,
  author = {Zelditch, S. and Zhou, P.},
  title = {Interface asymptotics of partial {Bergman} kernels around a critical level},
  journal = {Ark. Mat.},
  volume = {57},
  year = {2019},
  number = {2},
  pages = {471--492},
  doi = {10.4310/ARKIV.2019.v57.n2.a12},
  url = {https://doi.org/10.4310/ARKIV.2019.v57.n2.a12},
  note = {\url{https://doi.org/10.4310/ARKIV.2019.v57.n2.a12}},
}

@misc{ACMtrim,
  author = {{\'A}lvarez-Esteban, P. C. and del Barrio, E. and Cuesta-Albertos, J. A. and Matr{\'a}n, C.},
  title = {Similarity of probability measures through trimming},
  howpublished = {Manuscript},
  year = {2008},
  note = {\href{https://personales.unican.es/cuestaj/Similarity_of_Probabilities.pdf}{Author's version}},
}

@article{CLD,
  author = {Cascos, I. and L{\'o}pez-D{\'i}az, M.},
  title = {Consistency of the {$\alpha$}-trimming of a probability. {Applications} to central regions},
  journal = {Bernoulli},
  volume = {14},
  year = {2008},
  number = {2},
  pages = {580--592},
  doi = {10.3150/07-BEJ109},
  url = {https://doi.org/10.3150/07-BEJ109},
  note = {\url{https://doi.org/10.3150/07-BEJ109}},
}
\endgroup

\end{document}